\documentclass[11pt]{article}
\usepackage[T1]{fontenc}
\usepackage{lmodern,amsmath,amssymb,amsthm,mathtools,microtype,needspace}
\usepackage[margin=1.05in]{geometry}
\usepackage{tikz,flafter}
\usepackage[hidelinks]{hyperref}
\newtheorem{theorem}{Theorem}
\newtheorem{lemma}[theorem]{Lemma}
\newtheorem{proposition}[theorem]{Proposition}
\newtheorem{corollary}[theorem]{Corollary}
\newcommand{\A}{\mathcal A}
\newcommand{\R}{\mathbb R}
\newcommand{\dd}{\mathop{}\!d}

\title{Uniqueness of the embedded self-shrinking torus of revolution in $\R^3$}
\hypersetup{pdftitle={Uniqueness of the embedded self-shrinking torus of revolution in ℝ³},
  pdfsubject={Rotational self-shrinkers in three-dimensional Euclidean space}}
\makeatletter
\renewcommand{\maketitle}{%
  \begin{center}
    {\LARGE \@title\par}%
    \ifx\@author\@empty\else\vspace{.8em}{\large \@author\par}\fi
  \end{center}\vspace{.3em}}
\makeatother
\author{Xiuqing Duan\\[3pt]
  {\normalsize Division of Mathematical Sciences, Nanyang Technological University, Singapore}\\
  {\normalsize\texttt{xiuqing.duan@ntu.edu.sg}}}
\date{}
\begin{document}
\maketitle
\begin{abstract}
We prove that, up to an orthogonal transformation, Angenent's torus is the unique closed embedded self-shrinking torus of revolution in three-dimensional Euclidean space with fixed center and scale. This resolves the surface case of a conjecture of Kleene and M\o ller and identifies the variational torus of Drugan and Nguyen with Angenent's example. We first show that such a torus is symmetric under reflection in a plane perpendicular to its axis, using a Dirichlet eigenvalue estimate with Gaussian weight and a maximum principle. We then shoot arcs orthogonally from this plane and use a monotonicity argument to rule out a second closed embedded meridian.

\medskip
\noindent\textit{Keywords:} Mean curvature flow; self-shrinkers; Angenent torus; closed geodesics; shooting method; reflection symmetry; uniqueness.

\smallskip
\noindent\textit{2020 Mathematics Subject Classification:} Primary 53E10; Secondary 34B15, 53C22, 53C42.
\end{abstract}

\section{Introduction}

Self-shrinkers arise as blow-up limits at singularities of type~I in mean curvature flow \cite{huisken}. For a shrinker centered at the origin, with $\Sigma$ its slice at time $-1$, the corresponding flow is $\sqrt{-t}\,\Sigma$ for $t<0$. The round sphere is the only closed embedded self-shrinker of genus zero in $\R^3$, by Brendle's theorem \cite{brendle}. In genus one, Angenent constructed an embedded torus of revolution. Angenent then used the shrinking torus as a barrier to construct an embedded two-sphere that becomes singular before it becomes convex \cite[pp.~36--37]{ang}.

To specify the example and its scale, let $x$ be the coordinate along the axis of rotation and let $r$ be the distance from the axis. In the half-plane $r>0$ consider the metric
\[
  \omega^2(\dd x^2+\dd r^2),\qquad \omega=r\exp[-(x^2+r^2)/4].
\]
For a self-shrinker of revolution, the meridian, that is, the profile curve in this half-plane, is a geodesic of this metric.
Fix a simple closed geodesic supplied by Angenent's shooting construction, symmetric under reflection in $x=0$, and denote its surface of revolution by $\Sigma_A$ \cite[theorem on p.~28 and system~(6) on p.~29]{ang}.\footnote{We take the normalization from Angenent's shooting system~(6), which for $n=2$ is \eqref{eq:ode}. Its sphere has radius $2$ and its cylinder has radius $\sqrt2$. Squaring the length density gives exponent $-(x^2+r^2)/2$ in the metric, and the flow through the normalized surface $\Sigma_A$ at $t=0$ with extinction time $1$ is $\sqrt{1-t}\,\Sigma_A$. These factors differ from those in the homothety printed on pp.~21 and~27 and in the metric~(5) on p.~28 of \cite{ang}.}

\begin{theorem}\label{th:main}
Let $\Sigma\subset\R^3$ be a smooth, connected, closed, embedded surface diffeomorphic to $S^1\times S^1$. Suppose that $\Sigma$ is invariant under rotations about a line and satisfies
\[
  H=\tfrac12\langle X,\nu\rangle ,
\]
where $X$ is the position vector, $\nu$ is a unit normal and $H=\operatorname{div}_{\Sigma}\nu$ is the sum of the principal curvatures. Then $\Sigma=Q\Sigma_A$ for some $Q\in O(3)$.
\end{theorem}

\Needspace{9\baselineskip}%
Kleene and M\o ller showed that every smooth, connected, complete, embedded self-shrinker of revolution without boundary in $\R^3$ is a plane through the origin, a round cylinder of radius $\sqrt2$, a round sphere of radius $2$, or a surface diffeomorphic to a torus \cite[Theorem~2]{km}. In the last case they conjectured both reflection symmetry and coincidence with Angenent's example \cite[Remark~1]{km}. Theorem~\ref{th:main} identifies the fourth surface in their list. It also answers, in dimension two, the question of Drugan and Nguyen whether their variational construction produces the same torus \cite[Theorem~1 and p.~3726]{dn}. Embeddedness cannot be dropped from Theorem~\ref{th:main}: Drugan and Kleene constructed infinitely many immersed self-shrinking tori of revolution \cite{dk}. The classification of closed embedded genus-one shrinkers without assuming rotational symmetry, posed by Drugan, Lee and Nguyen \cite{dln}, and the higher-dimensional case of the Kleene--M\o ller conjecture both remain open.

Rotational symmetry alone allows the meridian to cross the line $x=0$ obliquely. Thus one must first prove reflection symmetry before restricting the problem to arcs that leave this line orthogonally. Ma, Muhammad and M\o ller proved compactness for complete embedded rotational shrinkers and, up to rigid motions, finiteness under the additional assumption of reflection in a plane perpendicular to the axis \cite{mmm}. Once reflection symmetry is known, each half of a closed meridian consists of an upper and a lower arc that leave $x=0$ orthogonally and meet at their first vertical tangent (Figure~\ref{fig:meridian}). Even then, a change in the starting height of such an arc moves both coordinates of its first vertical tangent. Peng gave another proof of Angenent's existence theorem by showing that the loci of these tangencies for the upper and lower arcs intersect \cite[Theorem~2]{peng}. Peng also gave a sufficient condition for local monotonicity of their coordinates \cite[Theorem~3]{peng} and proved a regional monotonicity theorem that treats some of the upper arcs in every hypersurface dimension $n\ge2$ and some of the lower arcs for $n\ge3$ \cite[Theorem~4]{peng}.

The geometric input for the proof of reflection symmetry in Proposition~\ref{prop:reflect} is Kleene and M\o ller's theorem, which states that an embedded closed meridian meets $x=0$ exactly twice \cite[Theorem~4(1)]{km}. The meridian therefore consists of an upper and a lower graph over an interval of the $x$-axis. A Dirichlet eigenvalue estimate with Gaussian weight on this interval shows that the meridian is convex (Lemma~\ref{lem:base} and Proposition~\ref{prop:convex}). Lemma~\ref{lem:chord}, which also uses the width bound of Proposition~\ref{prop:width}, then bounds the distances from the line $x=0$ to the endpoints of every horizontal chord. Finally, we compare the tangent angles of the meridian and of its reflection in $x=0$ at the right ends of their horizontal chords at each height (Figure~\ref{fig:meridian}). The chord bound allows the maximum principle, with $r$ as a comparison function, to show that these angles agree, which gives the symmetry.

Following Peng, we shoot arcs orthogonally from $x=0$ and regard the width $b$ and the radius $R$ of their first vertical tangent as functions of the starting height. A closed meridian gives an upper and a lower arc with the same $(b,R)$. Here $b<\sqrt2$ by Lemma~\ref{lem:chord}, and Lemma~\ref{lem:height} places the two starting heights in ranges where $b$ decreases with the starting height on upper arcs and increases on lower arcs (Lemma~\ref{lem:quarterwidth}). The radius $R$ increases with the starting height on both kinds of arcs as long as $b\le\sqrt2$ (Lemma~\ref{lem:quarterradius}). Since $b$ varies in opposite directions on upper and lower arcs while $R$ varies in the same direction, two pairs of arcs that match in width $b$ cannot both match in radius $R$. Hence Angenent's meridian is the only one, and Corollary~\ref{cor:derivatives} shows that it is a nondegenerate closed geodesic. Apart from Angenent's existence theorem and Kleene and M\o ller's two-crossing theorem, the proof uses elementary estimates for the meridian equation and its first variations.

\Needspace{12\baselineskip}\section{Convexity of the meridian}\label{sec:geometry}

Let $\Sigma$ be as in Theorem~\ref{th:main}. Its axis of rotation passes through the origin. To see this, write the axis as $c+\R\mathbf n$, where $|\mathbf n|=1$ and $c\perp\mathbf n$, and let $T$ be the half-turn about $\R\mathbf n$. Since $Tc=-c$, the half-turn about the axis is $X\mapsto TX+2c$. This isometry maps $\Sigma$ onto itself and the origin to $2c$, so $\Sigma$ also satisfies $H=\tfrac12\langle X-2c,\nu\rangle$. Subtracting this from the equation in Theorem~\ref{th:main} gives $\langle c,\nu\rangle=0$ on $\Sigma$. At a maximum of $X\mapsto\langle c,X\rangle$ on the closed surface $\Sigma$, the tangential projection of $c$ also vanishes. Hence $c=0$.

After an orthogonal transformation, we may assume that the axis is the $x$-axis, and we use the coordinates $(x,r)$ from the introduction. Away from the axis, $\Sigma$ is obtained by rotating its meridian, an embedded curve in the half-plane $r>0$. Suppose that $\Sigma$ meets the axis at a point $p$. The tangent plane at $p$ is invariant under all rotations about the axis and is hence perpendicular to it. Near $p$, the surface is therefore a disk given by a rotationally symmetric graph over this plane, and the meridian ends at $p$. Since $\Sigma$ is compact and connected, the meridian would then be an arc joining two points of the axis, and $\Sigma$ would be a sphere, a cylinder capped by a disk at each end. Hence, $\Sigma$ does not meet the axis, and its meridian is a simple closed curve in $r>0$.

Parametrize the meridian by Euclidean arclength $s$ and lift its tangent angle to a real-valued function $\theta$ on the universal cover. For the normal with meridian component $N=(-\sin\theta,\cos\theta)$, the principal curvatures are $-\theta_s$ and $\cos\theta/r$. The shrinker equation becomes
\begin{equation}\label{eq:ode}
 x_s=\cos\theta,\qquad r_s=\sin\theta,\qquad
 \theta_s=A(r)\cos\theta+\tfrac{x}{2}\sin\theta,\qquad
 A(r)=\tfrac1r-\tfrac r2 .
\end{equation}
The round cylinder has radius $\sqrt2$ and the round sphere radius $2$. The weight $\omega=r\exp[-(x^2+r^2)/4]$ satisfies $\theta_s=\partial_N\log\omega$. Thus the meridian is a geodesic for $\omega^2(\dd x^2+\dd r^2)$, and $2\pi\int\omega\dd s$ is the integral of $e^{-|X|^2/4}$ over the surface.

By \cite[Theorem~4(1)]{km}, the meridian meets $x=0$ exactly twice. Both crossings are transverse since the solution tangent to this line stays on it. At a vertical tangent, \eqref{eq:ode} gives $x_{ss}=-x/2$. Every critical point of $x$ on the positive excursion is consequently a strict maximum, and on the negative excursion it is a strict minimum. There is exactly one on each, at $x=b_+$ and at $x=-b_-$, respectively. We call $b_-$ and $b_+$ the axial half-widths. On $I=(-b_-,b_+)$, the meridian thus has an upper graph $u_h$ and a lower graph $u_l$, with $u_h>u_l$. Their intercepts are $a=u_h(0)$ and $d=u_l(0)$. On each side of $x=0$ the parts of these graphs joining the intercepts to the vertical tangent are called the upper and lower arcs. Together they form the right or left half of the meridian. On a single arc we use the outward axial coordinate, equal to $x$ on the right and $-x$ on the left, and again denote it by $x$. In this convention the slope tends to $-\infty$ on the upper graph and to $+\infty$ on the lower one. The two endpoints have positive radius.

For a graph $r=u(x)$ write $P=u'(x)$. On an inverse graph $x=g(r)$ we write $p=g'(r)$, so $p=1/P$ where both parametrizations are regular in the same axial coordinate. In the direct graph equation primes denote $x$-derivatives. Equation~\eqref{eq:ode} and its derivative give
\begin{equation}\label{eq:g}
 P'=(1+P^2)\big(A(u)+xP/2\big),\qquad
 P''=-(1+P^2)P/u^2\quad\text{at every zero of }P'.
\end{equation}
The second formula determines which way $P'$ can change sign. The case $P=P'=0$ gives the cylinder by uniqueness. We shall also use a quantity that detects the round sphere. Put $U=u^2$, $S=U-xU'/2=u(u-xP)$ and $Z=U+x^2-4$. Substitution in \eqref{eq:g}, followed by differentiation using $S''=-xU'''/2$, gives
\begin{align}
 2uP'&=(1+P^2)(2-S), &
 U''&=2-S+(4-S)P^2,\label{eq:SQ}\\
 Z''&=-(1+P^2)(S-4), &
 S''-\tfrac x2(1+P^2)S'&=x(S-4)PP'.\label{eq:SD}
\end{align}
In particular $S=4$ on the round sphere.

\begin{lemma}\label{lem:base}
The upper graph is strictly concave on $I$, and $a>2>d$.
\end{lemma}
\begin{proof}
Consider a graph in the outward coordinate $x\ge0$. At a radial minimum $x_0$, one has $P=0$, $S=u^2<2$ and $S'=x_0(S-2)/2\le0$. The slope and its derivative are positive immediately to the right. While $S<2$, \eqref{eq:SQ} keeps $P'>0$, and \eqref{eq:SD} yields
\begin{equation}\label{eq:Sfactor}
 (mS')'=mx(S-4)PP',\qquad
 m(x)=\exp\!\left[-\tfrac12\int_{x_0}^x t(1+P(t)^2)\dd t\right].
\end{equation}
Thus $S'<0$ to the right and $S$ stays below two. Such a minimum cannot precede a downward vertical tangent. At a radial maximum of height at least two we instead have $S\ge4$, $S'\ge0$, and $P,P'<0$ just to the right. Formula~\eqref{eq:Sfactor} preserves $S\ge4$ and $S'\ge0$, and \eqref{eq:SQ} preserves the two negative signs. Such a maximum cannot precede an upward vertical tangent. These arguments include a horizontal start at $x_0=0$. If $u(0)=2$ there, uniqueness gives the round sphere.

Choose the upper arc whose initial slope is nonpositive. Its slope is negative in the interior since a minimum cannot precede its downward vertical end. At a horizontal start an initial minimum and the cylinder are excluded for the same reason. Every zero of $P'$ with $P<0$ is a crossing from negative to positive by \eqref{eq:g}. If $P'$ were ever nonnegative, $P$ could therefore never tend to $-\infty$. We have proved $P'<0$ on this arc. Were $a\le2$, the initial values $S(0)=a^2\le4$ and $S'(0)=aP(0)\le0$ would keep $S\le4$ by \eqref{eq:Sfactor}, since $PP'>0$. Equality in both initial conditions gives $S\equiv4$ by linear uniqueness. But $S=u^2-xuP\to+\infty$ at the vertical end. Hence $a>2$.

Both upper arcs start with $P'(0)<0$ by \eqref{eq:SQ}, since $S(0)=a^2>4$. At the first zero of $P'$, the second formula in \eqref{eq:g} would force $P<0$. The derivative $P'$ would cross to positive and could not cross back while $P<0$. This would leave the slope bounded below or produce a radial minimum, both incompatible with the downward end. Thus the upper graph is strictly concave on both sides. Finally, choose the lower arc with nonnegative initial slope. If $d\ge2$, $P'$ starts negative and cannot cross to positive while $P>0$. Either the slope stays bounded above or there is a maximum of height at least two, possibly at the start. Neither possibility allows the upward vertical end. This proves $d<2$.
\end{proof}

\begin{lemma}\label{lem:S}
On the upper graph $S>4$, and on the lower graph $S<4$. On an outward upper arc with nonnegative initial slope, $S\ge a^2$. If $M$ is its maximum radius, then $S\ge M^2$ on the descent from that maximum and $S'>0$ in the open descent.
\end{lemma}
\begin{proof}
On the upper arc with nonpositive initial slope, $PP'>0$ in the interior. The endpoint values of $S$ are $a^2>4$ and $+\infty$. An interior minimum below four contradicts \eqref{eq:SD}. If $S$ touches four at a minimum, uniqueness for the homogeneous linear equation in $S-4$ gives $S\equiv4$. On the upper arc with nonnegative initial slope, concavity gives $u-xP\ge a$, so $S\ge a^2$ throughout the ascent. At the maximum $(z,M)$, one has $S=M^2>4$ and $S'=z(M^2-2)/2$. On the descent $PP'>0$, so \eqref{eq:Sfactor} gives $S'>0$ as long as $S>4$ and hence throughout. This also treats $z=0$.

On a lower arc the endpoint values of $S$ are $d^2<4$ and $-\infty$. At every point of height $u\ge2$ we must have $P>0$. Indeed, to reach such a height from $d<2$ with $P\le0$ would require a radial maximum of height at least two, excluded in the preceding proof. At the same points $P'>0$ as well. Once $P'$ is nonpositive with $P>0$ it cannot cross back to positive before the next maximum, and that maximum would again have height at least two. Remaining bounded above throughout is also incompatible with the upward vertical end. Thus $S<2$ wherever $u\ge2$, by \eqref{eq:SQ}. At a putative interior maximum of $S$ above four we would have $u<2$, hence $P<0$ by the definition of $S$, and $P'<0$ by \eqref{eq:SQ}. Now \eqref{eq:SD} gives $S''>0$. Touching four at a maximum is excluded by the same uniqueness argument as on the upper graph.
\end{proof}

Define $\mu(x)=e^{-x^2/4}$ and $\A w=\mu^{-1}(\mu w')'+w$. The advantage of squaring the radii is the identity
\begin{equation}\label{eq:OU}
                  \A(u^2-2)=(4-S)P^2 .
\end{equation}
It follows from \eqref{eq:SQ}. The right-hand side is nonpositive on the upper graph and nonnegative on the lower one by Lemma~\ref{lem:S}. Subtracting the two squared radii therefore gives a positive comparison function that vanishes at both ends of $I$.

\begin{proposition}\label{prop:convex}
The first Dirichlet eigenvalue of $w\mapsto-\mu^{-1}(\mu w')'$ on $I$ exceeds one. The lower graph is strictly convex, and $d<\sqrt2$.
\end{proposition}
\begin{proof}
Write $h=u_h^2-u_l^2$. By \eqref{eq:OU}, $\A h\le0$, with strict inequality on an open subinterval. Let $\chi$ be a positive first Dirichlet eigenfunction, of eigenvalue $\lambda_1$. Green's identity gives
\[
 (\lambda_1-1)\int_I\mu\chi h\dd x
        =-\int_I\mu\chi\A h\dd x>0 .
\]
To justify integration at the endpoints, let $t$ denote distance to the nearer endpoint. There $x_{ss}=-x/2\ne0$, so the two branches are smooth functions of $\sqrt t$. Thus $h=O(\sqrt t)$, $h'=O(t^{-1/2})$ and $\A h=O(t^{-3/2})$. Since $\chi=O(t)$ and $\chi'=O(1)$, the boundary term vanishes and the integrand on the right is integrable.

Suppose the lower graph has a local maximum. At any critical point $u''=A(u)$, and equality to zero would give the cylinder. Thus a maximum lies above $\sqrt2$, and a minimum below $\sqrt2$. The slopes at the left and right ends of $I$ are $-\infty$ and $+\infty$ in the global coordinate. There must therefore be a minimum on either side of this maximum. On the intervening component of $u_l>\sqrt2$, the function $w=u_l^2-2$ is positive with zero boundary values. Identity~\eqref{eq:OU} gives $\A w\ge0$, strictly somewhere. Integrating against $\mu w$ gives a Dirichlet Rayleigh quotient strictly below one, contradicting $\lambda_1(I)>1$ by domain monotonicity.

The lower graph now has exactly one minimum. Its slope is negative to the left of the minimum and positive to the right. Near both vertical ends $P'>0$ by \eqref{eq:g}, since $xP\to+\infty$ and $u$ tends to a positive limit. Left of the minimum, $P'$ could cross zero only from negative to positive, and right of it only from positive to negative. Its positivity at the respective ends excludes either crossing. Thus $P'>0$ on $I$. Evaluating \eqref{eq:g} at zero gives $A(d)>0$, as asserted.
\end{proof}

The upper and lower graphs bound a strictly convex domain. Their curvatures are nonzero on the open graphs by Lemma~\ref{lem:base} and Proposition~\ref{prop:convex}, and at the vertical ends by \eqref{eq:ode}.

\Needspace{9\baselineskip}
\section{The two axial half-widths}

To compare the endpoints of a horizontal chord in Lemma~\ref{lem:chord}, we need an upper bound on each axial half-width. For a chord crossing $x=0$, this bound complements the estimate in Lemma~\ref{lem:chord} on the product of the distances of its endpoints from $x=0$. For a chord on one side, let $0<x_1<x_2$ be the distances of its endpoints from $x=0$. The bound $x_2<8/3$ places both distances in the interval where the polynomial $f$ in \eqref{eq:width-quintic} below is positive. If $x_1^2+x_2^2\ge8$, it also gives $x_1^2\ge8-x_2^2>8/9$, a lower bound used in the proof of Lemma~\ref{lem:chord}.

Choose the orientation of the axis so that $u_h'(0)\ge0$. On either
side of $x=0$, we use the outward axial coordinate. The upper graph
then starts at angle $+\alpha$ on the side of width $b_+$ and at
angle $-\alpha$ on the side of width $b_-$, where $0\le\alpha<\pi/2$.
The latter arc descends throughout. On the former, the distance to the
point of maximum radius and the distance from there to the vertical tangent
must both be estimated.

\begin{proposition}\label{prop:width}
Each axial half-width is less than $8/3$.
\end{proposition}

\begin{proof}
Write $u$ for the upper graph in either outward coordinate,
$P=u'$ and $\theta=\arctan P$. Concavity gives $u-xP\ge a$, since
$(u-xP)'=-xP'\ge0$. By \eqref{eq:SQ} and Lemma~\ref{lem:S},
\[
 -\theta'=\frac{S/2-1}{u}
 \ge \max\left\{\frac1u,\frac a2-\frac1u\right\}\ge\frac a4 .
\]
On the side of width $b_-$ the angle decreases from $-\alpha$ to
$-\pi/2$. Its total decrease is at most $\pi/2$, so $b_-\le 2\pi/a$.
Here $Z=x^2+u^2-4$ has $Z'(0)\le0$ and $Z''<0$ by \eqref{eq:SD}.
Consequently $b_-^2+u(b_-)^2<a^2$, so $b_-<a$. Combined with
$b_-\le 2\pi/a$, this gives $b_-<\sqrt{2\pi}<8/3$.

On the side of width $b_+$ let $(z,M)$ be the point of maximum
radius, with $z=0$ when $\alpha=0$. Set $B(t)=t/2-1/t$. For
$0\le x\le z$ we have $u\ge a>2$ and $-\theta'\ge a/2-1/u\ge
B(a)>1/2$. Thus $-P'\ge1/2$, and integration back from $P(z)=0$
gives
\[
 P(x)\ge (z-x)/2,\qquad M\ge a+z^2/4>2+z^2/4 .
\]

To bound $z$, observe that $w=u^2-2$ stays positive and increases
up to the maximum, while $\A w\le0$ by \eqref{eq:OU}. We compare it
with an odd polynomial whose derivative changes sign. Starting with
the linear term $x$ and cancelling the coefficients of $x$ and $x^3$
in $\A f$ gives
\begin{equation}\label{eq:width-quintic}
 f(x)=x-\frac{x^3}{12}-\frac{x^5}{480},\qquad
 \A f=\frac{x^5}{320}.
\end{equation}
This choice also gives a comparison we shall use for horizontal
chords. For any twice differentiable $w$, the weighted Wronskian satisfies
\begin{equation}\label{eq:width-wronskian}
 [\mu(fw'-f'w)]'=\mu(f\A w-w\A f).
\end{equation}
For $w(0)>0$ the Wronskian starts at $-w(0)<0$ and decreases as long as
$x>0$, $w>0$, $\A w\le0$ and $f\ge0$. Let $x_0$ be the first positive zero of
$f'$. We have $f'(0)=1$ and $f'(15/8)=-1003/131072<0$, so
$x_0<15/8$ and $f>0$ on $(0,x_0]$. If $z\ge x_0$, evaluating the
Wronskian at $x_0$ would give $w'(x_0)<0$, whereas $w'=2uP\ge0$ on
$[0,z]$. Hence $z<15/8$. In particular $z^2<4$, and the lower bound
on $M$ gives
\[
 B(M)\ge B(2+z^2/4)
 =\frac12+\frac{z^2}{8}+\frac{z^2}{2(8+z^2)}
 \ge \frac12+\frac{z^2}{6}=:\kappa .
\]

On the descending arc $z<x<b_+$ we have $P,P'<0$ and, by
Lemma~\ref{lem:S}, $S\ge M^2$ and $S'>0$. Thus
$U''=-2-(1+P^2)(S-4)$ decreases strictly there. Integrating the
bound $U''\le2-M^2$ from $U(z)=M^2$, $U'(z)=0$, and taking the
limit at the vertical tangent gives
\[
 (b_+-z)^2\le\frac{M^2-u(b_+)^2}{M^2/2-1}<4 ,
\]
where $M>2$. This proves the assertion when $z\le2/3$.

For $2/3\le z<15/8$, we retain the contribution of $z$ to the
turning angle. Set $S_z=U-(x-z)U'/2$. At the maximum $S_z=M^2$
and $S_z'=0$. Since $S_z''=-(x-z)U'''/2>0$ on the descent, we have
$S_z\ge M^2$ there. Using $S=S_z-zuP$ and $v=-\theta$, we obtain
\[
 v'=\frac{S_z/2-1}{u}+\frac z2\tan v
 \ge \kappa+\frac z2\tan v ,
\]
because $u\le M$ and $(M^2/2-1)/M=B(M)\ge \kappa$. Now $v$ increases
from $0$ to $\pi/2$. With $c=z/2>0$, this yields
\[
 b_+-z\le \int_0^{\pi/2}\frac{\dd v}{\kappa+c\tan v}
 \le\frac{\pi}{4}\max\left\{\frac1\kappa,\frac{2}{\kappa+c}\right\}.
\]
For the second inequality, pair the integrands at $v$ and $\pi/2-v$.
Their sum is $(2\kappa+cT)/(\kappa^2+c^2+\kappa cT)$, where $T=\tan v+\cot v\ge2$.
This quotient of affine functions has its supremum at $T=2$ or in
the limit $T\to\infty$.

As $\pi<22/7$, it remains to check the positivity on $[2/3,15/8]$ of
\[
 D_1(z)=(8/3-z)\kappa-11/14,\qquad D_2(z)=(8/3-z)(\kappa+z/2)-11/7.
\]
Here $D_1'=-z^2/2+8z/9-1/2<0$ and $D_2''=-z-1/9<0$. Their minima are
therefore controlled by the three values
\[
 D_1(15/8)=\frac{1591}{21504},\qquad
 D_2(2/3)=\frac{46}{189},\qquad D_2(15/8)=\frac{655}{21504}.
\]
They are all positive, so $b_+<8/3$ also in this range.
\end{proof}

\section{Horizontal chords and reflection symmetry}\label{sec:chord}

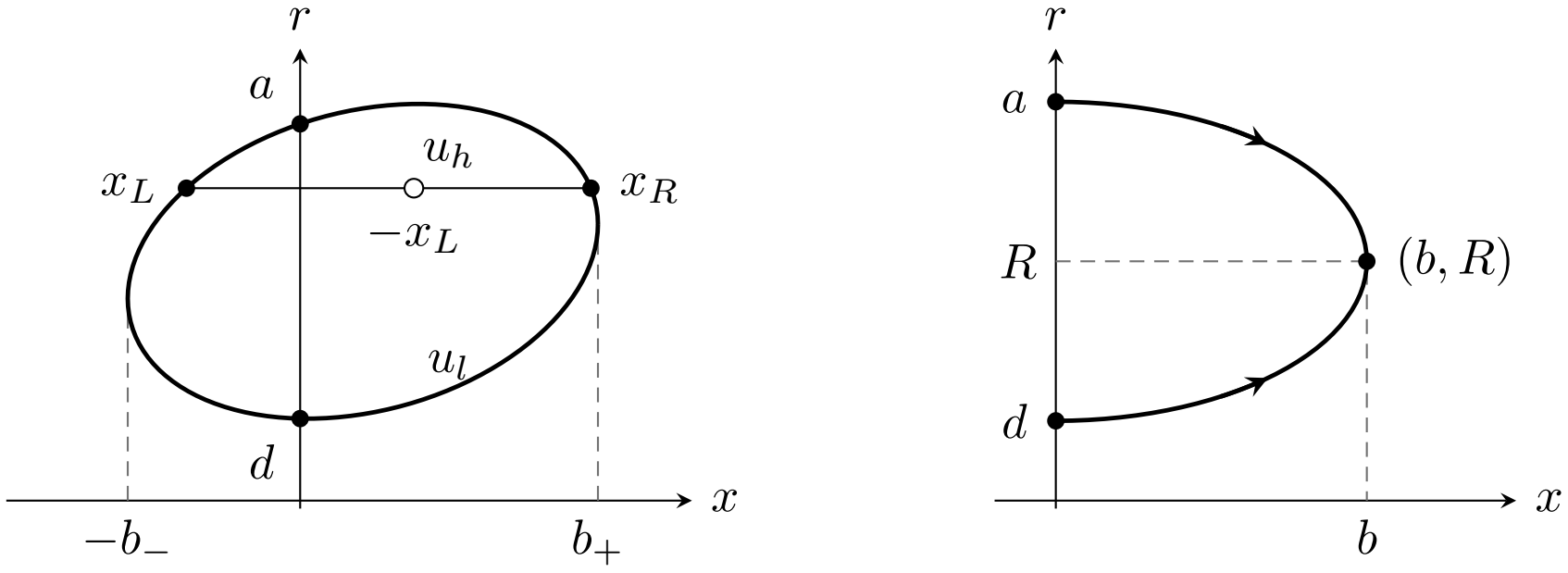
\begin{figure}[htbp]
\centering
\begin{tikzpicture}[font=\small,>=stealth,
    axis/.style={->,thin}, guide/.style={densely dashed,thin,black!55},
    meridian/.style={line width=0.9pt}, meridian point/.style={circle,fill,inner sep=1.25pt}]
  \begin{scope}[x=1.40cm,y=0.95cm]
    \draw[axis] (-1.50,0)--(2.00,0) node[right] {$x$};
    \draw[axis] (0,-0.06)--(0,3.40) node[above] {$r$};
    \draw[guide] (-0.88,0)--(-0.88,1.52) (1.52,0)--(1.52,2.08);
    \node[below] at (-0.88,0) {$-b_-$};
    \node[below] at (1.52,0) {$b_+$};
    \draw[meridian] plot[variable=\t,domain=0:360,samples=121]
      ({0.32+1.20*cos(\t)},{1.80+1.15*sin(\t)+0.28*cos(\t)});
    \node[meridian point,label=above left:$a$] at (0,2.83369) {};
    \node[meridian point,label=below left:$d$] at (0,0.61698) {};
    \node at (0.76,2.61) {$u_h$};
    \node at (0.76,1.02) {$u_l$};
    \pgfmathsetmacro{\squareamp}{0.28*0.28+1.15*1.15}
    \pgfmathsetmacro{\chordmid}{0.32+1.20*0.28*0.55/\squareamp}
    \pgfmathsetmacro{\chordspan}{1.20*1.15*sqrt(\squareamp-0.55*0.55)/\squareamp}
    \coordinate (cl) at ({\chordmid-\chordspan},2.35);
    \coordinate (cr) at ({\chordmid+\chordspan},2.35);
    \coordinate (ci) at ({\chordspan-\chordmid},2.35);
    \draw[thin] (cl)--(cr);
    \node[meridian point,label=left:$x_L$] at (cl) {};
    \node[meridian point,label=right:$x_R$] at (cr) {};
    \draw[fill=white,thin] (ci) circle[radius=1.9pt];
    \node[below=2pt] at (ci) {$-x_L$};
  \end{scope}
  \begin{scope}[shift={(5.4cm,0cm)},x=1.75cm,y=0.95cm]
    \draw[axis] (-0.25,0)--(1.88,0) node[right] {$x$};
    \draw[axis] (0,-0.06)--(0,3.40) node[above] {$r$};
    \draw[guide] (0,1.80)--(1.27,1.80)--(1.27,0);
    \node[below] at (1.27,0) {$b$};
    \node[left] at (0,1.80) {$R$};
    \draw[meridian] plot[variable=\t,domain=-90:90,samples=61]
        ({1.27*cos(\t)},{1.80+1.20*sin(\t)});
    \foreach \a/\b in {58/47,-58/-47}{
      \draw[->,line width=0.9pt] plot[variable=\t,domain=\a:\b,samples=8]
        ({1.27*cos(\t)},{1.80+1.20*sin(\t)});}
    \node[meridian point,label=left:$a$] at (0,3.00) {};
    \node[meridian point,label=left:$d$] at (0,0.60) {};
    \node[meridian point,label=right:{\((b,R)\)}] at (1.27,1.80) {};
  \end{scope}
\end{tikzpicture}
\caption{Meridian coordinates, shown schematically. On the left, the open circle is the reflection of the left chord endpoint in $x=0$. On the right, after symmetry is known, the arrows follow the two orthogonal arcs to their common vertical tangent.}
\label{fig:meridian}
\end{figure}

Let $r_{\min}$ and $r_{\max}$ be the extreme radii of the meridian.
At each intermediate radius $r$, strict convexity gives a horizontal
chord with endpoints $(x_L(r),r)$ and $(x_R(r),r)$, where
$x_L(r)<x_R(r)$. Reflection in $x=0$ carries the left endpoint to
$(-x_L(r),r)$. We shall compare the tangent angles there and at the
right endpoint, as shown in Figure~\ref{fig:meridian}. Completing a square in their differential equation
will give the lower bound $1/2-(x_R^2+x_L^2)/16$ for a coefficient
in the comparison. This accounts for the constant $8$ in the
following lemma.

\begin{lemma}\label{lem:chord}
For $r_{\min}<r<r_{\max}$ the chord endpoints satisfy
\[
 x_R(r)^2+x_L(r)^2<8.
\]
Also, $lb<2$ whenever $l,b>0$ and $(-l,b)\subseteq I$. In particular
$b_-b_+<2$.
\end{lemma}

\begin{proof}
We first prove the product estimate. Reverse the axial coordinate
if necessary so that $b\ge l$, and take $\psi(x)=(x+l)(b-x)$ on
$(-l,b)$. Extending $\psi$ by zero gives an admissible Dirichlet
test function on $I$. By Proposition~\ref{prop:convex},
\[
 \int_{-l}^b\mu\psi\A\psi\dd x
 =\int_{-l}^b\mu(\psi^2-(\psi')^2)\dd x<0,\qquad
 \A\psi=lb-2+\frac{b-l}{2}x .
\]
The moment $\int_{-l}^b x\mu\psi\dd x$ is nonnegative. Indeed,
pairing $x$ with $-x$ on $(-l, l)$ uses
$\psi(x)-\psi(-x)=2(b-l)x$ for $0<x<l$, and $x\mu\psi\ge0$ on
$[l,b]$. Inserting $\A\psi$ into the integral above thus gives
\[
 0>\int_{-l}^b\mu\psi\A\psi\dd x
    \ge (lb-2)\int_{-l}^b\mu\psi\dd x.
\]
Since $\psi>0$ in the interior, $lb<2$. Taking $(-l,b)=I$ gives the claim
for the half-widths.

Suppose first that the chord contains a point on $x=0$. An endpoint
at zero gives the assertion immediately, since the other has square
less than $64/9$. Otherwise, let $l\le b$ be the distances of the two
endpoints from $x=0$. The product estimate gives $lb<2$, and
Proposition~\ref{prop:width} gives $b<8/3$. If $l^2+b^2\ge8$,
then $4\le b^2<64/9$. Since $y(8-y)$ decreases for $y\ge4$, this
would imply
\[
 (lb)^2\ge b^2(8-b^2)>\frac{512}{81}>4,
\]
contradicting $lb<2$.

It remains to consider a chord on one side of $x=0$. By orienting
the axis toward this chord we may write its endpoint coordinates as
$0<x_1<x_2$. Its radius lies either above $a$ or below $d$, since
for $d\le r\le a$ the chord contains $(0,r)$. We identify the graph
on which the chord first meets the meridian when approached from
$x=0$.

If $r>a$, then $u_l(0)<r$ and $u_l(x_2)\le r$. Convexity gives
$u_l(x_1)<r$, so $u_h(x_1)=r$ and $u_h(x_2)\ge r$. Put
$w=u_h^2-2$. Upper concavity and the endpoint bounds $u_h(0)=a>2$,
$u_h(x_2)\ge r>a$ give $w>0$ throughout $[0,x_2]$.
If $r<d$, we have $u_h(0)>r$ and $u_h(x_2)\ge r$. Upper concavity
now gives $u_h(x_1)>r$, so $u_l(x_1)=r$ and $u_l(x_2)\le r$.
Put $w=2-u_l^2$. Lower convexity and $u_l(0)=d<\sqrt2$ give
$w>0$ on $[0,x_2]$. In either case $w(x_2)\ge w(x_1)>0$, and
\eqref{eq:OU} with Lemma~\ref{lem:S} gives $\A w\le0$ in the
interior.

The polynomial $f$ of \eqref{eq:width-quintic} is positive up to
$x_2$. Indeed $x_2\le \max\{b_+,b_-\}<8/3<\sqrt8$ and
\[
 \frac{f(x)}{x}\ge1-\frac8{12}-\frac{64}{480}=\frac15
 \qquad(0<x\le\sqrt8).
\]
Equation~\eqref{eq:width-wronskian} gives
$\mu(fw'-f'w)\le-w(0)<0$, so $w/f$ decreases strictly on $(0,x_2)$.
By continuity this gives $w(x_2)/f(x_2)<w(x_1)/f(x_1)$ even if
$x_2$ is a vertical tangent. Thus $f(x_2)>f(x_1)$. As $f''<0$ on
$x>0$ and $f'(2)<0$, it follows that $x_1<2$.

Suppose now that $x_1^2+x_2^2\ge8$. Put $s=x_1$ and
$t=\sqrt{8-s^2}$. We have $2<t\le x_2$ and $8/9<s^2<4$, since
$x_2<8/3$. For $m=st$, the identity $m^2=s^2(8-s^2)$ yields
$5/2<m\le4$, using $(8/9)(8-8/9)=512/81>25/4$. On the circle
$s^2+t^2=8$, the divided difference of $f$ takes the form
\[
 \frac{f(t)-f(s)}{t-s}
 =1-\frac{8+m}{12}-\frac{64+8m-m^2}{480}
 <1-\frac78-\frac{2}{15}<0 .
\]
Here $8m-m^2>0$. Since $f$ decreases beyond $2$,
$f(x_2)\le f(t)<f(s)=f(x_1)$, a contradiction.
\end{proof}

\begin{proposition}\label{prop:reflect}
The meridian is invariant under reflection in $x=0$.
\end{proposition}

\begin{proof}
Regard $g_1=x_R$ and $g_2=-x_L$ as functions of $r$ on
$(r_{\min},r_{\max})$. Their graphs are the right branches of the meridian
and of its reflection, respectively. Write $p_i=g_i'$,
$y_i=\arctan p_i$, and $B=r/2-1/r$. With $r$ as independent
variable, \eqref{eq:ode} gives
\[
 y_i'=Bp_i-g_i/2 .
\]
Indeed $p_i=\cot\theta$ on each right branch oriented toward
increasing $r$, so $y_i'=-\theta_s/\sin\theta$. This formula holds
also at a vertical tangent of the meridian, where $p_i=0$.

At the bottom of each right branch the tangent is horizontal and
the branch initially moves to the right as $r$ increases. At the
top it moves to the left and again becomes horizontal. These extrema
are nondegenerate by \eqref{eq:ode}, since $r_{\min}\le d<\sqrt2$ and
$r_{\max}\ge a>2$. Thus $y_1$ and $y_2$ both
tend to $+\pi/2$ at $r_{\min}$ and to $-\pi/2$ at $r_{\max}$.
In particular, their difference $v=y_1-y_2$ extends continuously
by zero to the two endpoints.

The divided difference of the tangent function,
\[
 k=\frac{p_1-p_2}{v}=\int_0^1\sec^2(y_2+t v)\dd t ,
\]
is positive and smooth on the open radial interval, with
$k=\sec^2 y_1$ when $v=0$. Subtracting the two angle equations gives
$v'=Bkv-(g_1-g_2)/2$. Differentiate once more and use
$B'=1/2+r^{-2}$ to obtain
\begin{equation}\label{eq:ref}
 \mathcal L v:=v''-Bk v'-k\big[r^{-2}+B(\log k)'\big]v=0 .
\end{equation}
We use $r$ as a positive comparison function. Since $B+1/r=r/2$,
\[
 \mathcal L(r)=-rk\big[\tfrac12+B(\log k)'\big].
\]
It remains to estimate the logarithmic derivative of $k$.

Write $\delta=1/v-\cot v$, with its continuous value $0$ at $v=0$,
and set $w_1=p_1-\delta$, $w_2=p_2+\delta$. The identity
$k=\sin v/(v\cos y_1\cos y_2)$ gives
$(\log k)'=w_1y_1'+w_2y_2'$. As $|y_i|<\pi/2$, we have $|v|<\pi$.
For $0<v<\pi$,
\[
 0\le\delta\le\tan(v/2)\le\frac{p_1-p_2}{2}.
\]
In fact $\sin v-v\cos v$ has derivative $v\sin v\ge0$ and vanishes
at zero. The middle inequality follows from
$\tan(v/2)-\delta=1/\sin v-1/v\ge0$. For the last one, use
$p_1-p_2=\sin v/(\cos y_1\cos y_2)$ and
$2\cos y_1\cos y_2=\cos v+\cos(y_1+y_2)\le1+\cos v$.
Interchanging the two indices when $v<0$, and using $\delta=0$
when $v=0$, gives in all cases
\[
 \sum_{i=1}^2 (w_ip_i-w_i^2)=\delta(p_1-p_2-2\delta)\ge0.
\]
Substituting the angle equations and completing the square gives,
for either sign of $B$,
\begin{align*}
 B(\log k)'
 &=B^2\sum_i w_ip_i-\frac{B}{2}\sum_i w_ig_i\\
 &\ge \sum_i\left(Bw_i-\frac{g_i}{4}\right)^2
       -\frac{g_1^2+g_2^2}{16}.
\end{align*}
Lemma~\ref{lem:chord} gives $g_1^2+g_2^2<8$. Hence
$1/2+B(\log k)'>0$ and $\mathcal L(r)<0$ on the whole open
interval.

Finally put $\phi=v/r$. Since $r_{\min}>0$, $\phi$ is continuous
on $[r_{\min},r_{\max}]$ and vanishes at both ends. On the interior,
\[
 0=\mathcal L v=r\phi''+(2-Bkr)\phi'+\phi\,\mathcal L(r).
\]
A positive maximum of $\phi$ would occur in the interior, where
$\phi'=0$ and $\phi''\le0$. The right-hand side would then be
negative. Applying the same argument to $-\phi$ excludes a negative
minimum. This uses the differential equation only at interior
points, where its coefficients are regular. Thus $v\equiv0$.
Returning to $v'=Bkv-(g_1-g_2)/2$ gives $x_R=-x_L$ at every
intermediate radius. Taking the closure proves the symmetry of the
whole meridian.
\end{proof}

\section{The heights at the two orthogonal crossings}\label{sec:heights}

By Proposition~\ref{prop:reflect}, the meridian has horizontal tangents at its intercepts $a$ and $d$. Its two axial half-widths are equal, so Lemma~\ref{lem:chord} gives $b^2=b_-b_+<2$ for their common value $b$. The following lemma places $d$ and $a$ in the ranges of starting heights used in Section~\ref{sec:orthogonal}.

\begin{lemma}\label{lem:height}
One has $A(d)>1/b$ and $-A(a)>1/b$. In particular,
\[
 0<d<\tfrac12(\sqrt{10}-\sqrt2)<1,\qquad
 a>\tfrac12(\sqrt{10}+\sqrt2),\qquad a^2>3+\sqrt5 .
\]
\end{lemma}
\begin{proof}
On the interior of either arc let $P=u'$, let $\epsilon$ be its constant sign, and put $q=|P|/\sqrt{1+P^2}$. This is the absolute radial component of the unit tangent. It runs from zero at the intercept to one at the vertical point. We compare $q$ with the linear function $x$ to estimate its initial derivative from its value at the other end.

Write $\omega=u\exp[-(x^2+u^2)/4]$. From \eqref{eq:g} one obtains
\[
 q'=\frac{\epsilon A(u)}{\sqrt{1+P^2}}+\frac{xq}{2},\qquad
 \frac{\omega'}{\omega}=A(u)P-\frac{x}{2},\qquad
 (\omega q')'=-\frac{\omega q}{u^2}.
\]
Using the last two identities in the derivative of $J=\omega(xq'-q)$ gives
\[
                   J'=-\omega q A(u)(P+x/u).
\]
On the lower arc $P+x/u>0$ and $A(u)$ decreases from $A(d)>0$, since $d<\sqrt2$ by Proposition~\ref{prop:convex}. On the upper arc Lemma~\ref{lem:S} gives $S\ge a^2>4$, so \eqref{eq:SQ} yields $(u^2)''\le2-a^2<-2$. Since $(u^2)'(0)=0$, this gives $P+x/u<0$. Here $A(u)$ increases from $A(a)<0$ by Lemma~\ref{lem:base}. On either arc $J'$ is negative near zero and can change sign only once, from negative to positive. Also $J(0)=0$. At the other end $q\to1$ and the formula for $q'$ gives $q'\to b/2$. Consequently
\[
              J(b^-) = \omega(b)(b^2/2-1)<0 .
\]
These two endpoint values and the single sign change of $J'$ give $J<0$ on the open arc. Thus $q/x$ decreases strictly, from $|A(u(0))|$ to $1/b$. This proves both inequalities. Solving $A(d)>1/\sqrt2$ and $-A(a)>1/\sqrt2$ gives the displayed bounds.
\end{proof}

\section{Comparison of the orthogonal shooting families}\label{sec:orthogonal}

A symmetric meridian gives two solutions of \eqref{eq:g} with horizontal
initial tangent, one starting at height $d$ and the other at height $a$.
Their first vertical tangents occur at the same point. To compare two
possible meridians, we vary the starting height through values for
which the resulting arcs need not belong to a closed meridian. Write
$u(x,e)$ for the solution with $u(0,e)=e$ and $u_x(0,e)=0$. We use
$P$ for the slope $dr/dx$ and $p$ for the inverse slope $dx/dr$. Set
\[
 P=u_x,\qquad \Lambda=1+P^2,\qquad \theta=\arctan P,\qquad
 S=u(u-xP),\qquad \sigma=A(e)=1/e-e/2.
\]
On the graph, primes denote derivatives in $x$. The equations become
\begin{equation}\label{eq:quartergraph}
 \theta'=\frac{xP}{2}+\frac1u-\frac u2=\frac{2-S}{2u},
 \qquad P'=\Lambda\theta'.
\end{equation}

\Needspace{11\baselineskip}
\begin{lemma}\label{lem:quarterfamily}
For $0<e<1$ the solution reaches a first upward vertical tangent at a
point $(b(e),R(e))$ with $0<b(e)<\infty$ and $e<R(e)<\infty$.
For $e>2$ it reaches a first downward vertical tangent with
$0<b(e)<\infty$ and $0<R(e)<e$. The arcs from $x=0$ to their first vertical
tangents form the lower shooting family for $0<e<1$ and the upper
shooting family for $e>2$. On each interval the width $b(e)$ and the vertical
radius $R(e)$, the radius at the first vertical tangent, depend
smoothly on $e$. In the interior of each arc,
\begin{equation}\label{eq:increasingquotient}
 \frac{xP'}{P}>1.
\end{equation}
On the lower arc $P,P'>0$ and $S<2$. On the upper arc $P,P'<0$,
$S'>0$ and $S\ge e^2$. At the vertical tangent the arclength derivative
$\theta_s$ equals $b/2$ on the lower arc and $-b/2$ on the upper arc.
\end{lemma}
\begin{proof}
For these values of $e$, the existence of the first vertical tangent,
the sign of $P'$ before it, and the continuity of $(b(e),R(e))$ are
contained in \cite[Theorem~1]{peng}; see also \cite{dk}. We include a
proof because the same argument gives \eqref{eq:increasingquotient}.
For small $x>0$, both $P$ and $P'$ have the sign of $\sigma$.
Consider first the upper arc. By \eqref{eq:SQ} and \eqref{eq:SD},
\[
 (u^2)''=-2-\Lambda(S-4),\qquad (S-4)''-\tfrac12 x\Lambda(S-4)'=xPP'(S-4).
\]
At $x=0$ we have $S=e^2>4$ and $S'=0$. As long as $P,P'<0$ and
$S>4$, multiplication by $\exp(-\tfrac12\int_0^x t \Lambda(t)\,dt)$ in the
second equation gives $S'>0$. Thus $S\ge e^2$ and
\eqref{eq:quartergraph} gives $P'<0$. These inequalities persist on
the entire graph.

To prove \eqref{eq:increasingquotient}, set $\tau=u^{(4)}(0,e)$.
The solution is even in $x$ by uniqueness. Differentiating
\eqref{eq:quartergraph} at zero gives
\begin{equation}\label{eq:quarterexpansion}
 u=e+\tfrac12\sigma x^2+\tfrac1{24}\tau x^4+O(x^6),\qquad
 \frac{\tau}{\sigma}=2\sigma^2+\tfrac12-1/e^2
                    =\frac{(e^2-1)(e^2-2)}{2e^2}.
\end{equation}
In both ranges of $e$, the quotient $Q=xP'/P$ therefore equals
$1+(\tau/3\sigma)x^2+O(x^4)>1$ for small $x>0$. Suppose it first
reaches one at an interior point. On the lower arc we may argue up to
this first contact since $P'>P/x>0$ while $P>0$ and $Q>1$, so $P$
cannot vanish first. At contact $Q'=xP''/P$. By differentiation of
\eqref{eq:quartergraph},
\[
 P''=\Lambda\big(2P(\theta')^2+xP'/2-P/u^2\big),\qquad
 Q'=\frac{x\Lambda}{2u^2}\big((2-S)^2+u^2-2\big)
 \quad\text{at }Q=1.
\]
The last expression is positive on the upper arc since $S\ge e^2>4$.
On the lower arc $(u-xP)'=-xP'<0$ up to contact, giving $S\le eu<u$.
For $u\le\sqrt2$ it follows that
$(2-S)^2+u^2-2>(2-u)^2+u^2-2=2(u-1)^2$.
For $u>\sqrt2$ positivity is immediate. In either case $Q'>0$
contradicts first contact from above. This proves
\eqref{eq:increasingquotient}, and on the lower arc gives $P'>0$ and
hence $S<2$ by \eqref{eq:quartergraph}.

Let $b$ be the right endpoint of the maximal graph with $u>0$.
On the lower arc $P/x$ increases. Integrating $P(t)\le tP(x)/x$ over
$[0,x]$ gives $u\le e+xP/2$. Two consequences of
\eqref{eq:quartergraph} are
\[
 \theta'\ge u/2+1/u-e\ge\sqrt2-e,\qquad
 \theta'\ge xP/4-e/2.
\]
Since $\theta<\pi/2$, the first inequality gives $b<\infty$. The second
then gives $\int_{b/2}^b P\,dx<\infty$. Thus $u$ has a finite limit
$R>e$. If the increasing slope were bounded, \eqref{eq:g} would extend
the graph past $b$. Consequently $P\to+\infty$.

On the upper arc $(u^2)''\le-2$ gives $b\le e$. If $u$ tended to zero
at $b$, the inverse graph $x=g(r)$ would satisfy
\[
 S=r^2-\frac{gr}{g'}\ge e^2,\qquad |g'|\le\frac{br}{e^2-r^2}.
\]
Here the derivative is in $r$ and $g'<0$. In particular
$q=g'/\sqrt{1+g'^2}$ tends to zero. Inverting \eqref{eq:quartergraph}
gives
\[
 \frac{d}{dr}\big(r\exp(-r^2/4)q\big)
 =-\tfrac12 r\exp(-r^2/4)g\sqrt{1-q^2}.
\]
Since $g\to b$, integration from zero gives $g'=-br/4+o(r)$. Hence
$S\to4$, contrary to $S\ge e^2>4$. It follows that $u$ tends to a
positive limit $R<e$. As before, a bounded slope would extend the graph,
so $P\to-\infty$.

Each arc has length at most $b+|R-e|$ and ends at a regular point of
\eqref{eq:ode}. There $\theta_s=(b/2)\sin\theta=\pm b/2$. The implicit
function theorem gives a smooth arclength at which the nearby solution
reaches the same angle. This is its first vertical tangent. Indeed,
$\cos\theta$ has a positive minimum on every closed initial subarc
ending short of the vertical, and $\theta_s$ retains its sign in a
neighborhood of the endpoint. The coordinates $b$ and $R$ are therefore
smooth functions of $e$.
\end{proof}

Inequality~\eqref{eq:increasingquotient} says that $|P|/x$ increases
along both arcs. In the inverse graph this gives $(g g_r)'<0$, where
$x=g(r)$ and the prime denotes differentiation in $r$. We use this
inequality in Lemma~\ref{lem:quarterradius} to estimate the change
in the vertical radius.

\begin{lemma}\label{lem:quarterwidth}
One has $b'(e)>0$ for $0<e<1$ and $b'(e)<0$ for
$e\ge\sqrt{3+\sqrt3}$.
\end{lemma}
\begin{proof}
At fixed $x$ set $\xi=\partial_e u$ and $\chi=\partial_e\theta$.
Differentiation gives
\[
 \xi'=\Lambda\chi,\qquad \chi'=x\Lambda\chi/2-C\xi,\qquad
 C=\tfrac12+u^{-2},\qquad \xi(0)=1,\quad\chi(0)=0.
\]
In particular $\chi'(0)=-C(0)<0$. Put $U=u^2$ and
$\gamma=C'/C=-4P/[u(U+2)]$. Eliminating $\xi$ gives $L_x\chi=0$, where
\[
 L_x z=z''-(x\Lambda/2+\gamma)z'
       +(\Lambda/u^2-x\Lambda'/2+\gamma x\Lambda/2)z.
\]
We compare $\chi$ with a positive function $\phi$ that vanishes linearly
at zero and satisfies $L_x\phi<0$.

On the lower arc take $\phi=x/u$. Using $\Lambda'/\Lambda=2P\theta'$ and
$2u\theta'=2-S$, we obtain
\[
 \frac{L_x\phi}{\phi}
 =\frac{P/u}{2x(U+2)}
      \left\{-4S+x^2\Lambda\big[(U+2)S-2(U+4)\big]\right\}.
\]
If $0\le S<2$, the expression in brackets is negative and so are the
braces. If $S<0$, put $v=xP/u>1$. Then $S=U(1-v)$ and $x^2\Lambda\ge Uv^2$.
The braces are bounded above by $U[4(v-1)-2v^2(U+4)]<0$. Since $P>0$,
this proves $L_x\phi<0$ on the lower arc.

On the upper arc take $\phi=x$. The same identities give
\[
 \frac{2U L_x x}{x\Lambda}=2-U-\frac{2U\gamma}{x\Lambda}
       -(S-U)\left(S-\frac{2(U+4)}{U+2}\right).
\]
Here $\gamma>0$, $S-U=-xuP>0$ and $2(U+4)/(U+2)<4\le S$.
This proves strict negativity when $U\ge2$. When $U<2$, the product
in the last term is at least $(e^2-2)(e^2-4)\ge2$ by hypothesis.
Thus $L_x\phi<0$ also on the upper arc.

Set $m=\exp[-\int_0^x(t\Lambda(t)/2+\gamma(t))\,dt]$. The Wronskian
satisfies
\[
 \big[m\phi^2(\chi/\phi)'\big]'=-m\chi L_x\phi.
\]
The expression in brackets vanishes at zero, and
$\chi/\phi\to c:=\chi'(0)/\phi'(0)<0$. As long as $\chi<0$, the
right side is negative. Hence $\chi/\phi$ decreases and cannot reach
zero. This gives $\chi\le c\phi$ on $(0,b)$. In particular
$\limsup_{x\uparrow b}\chi<0$ since $\phi(b^-)>0$.

To pass from fixed $x$ to the vertical tangent, write $X(s,e)$ and
$\Theta(s,e)$ for the axial coordinate and lifted angle at arclength $s$.
The chain rule at fixed $x=X(s,e)$ gives
\[
 \chi=\Theta_e-\Theta_s\frac{X_e}{\cos\Theta}.
\]
At the vertical we have $X_e=b'(e)$ because $X_s=0$. If $b'(e)=0$,
both numerator and denominator of $X_e/\cos\Theta$ vanish there.
Their $s$-derivatives are $-\sin\Theta\,\Theta_e$ and
$-\sin\Theta\,\Theta_s$, respectively, and $\Theta_s\ne0$. Thus
$X_e/\cos\Theta\to\Theta_e/\Theta_s$ at the vertical, which would
give $\chi\to0$. It follows that $b'(e)\ne0$. Multiplying the last
display by $\cos\Theta>0$ and taking the limit now gives
$-\Theta_s b'(e)<0$. The endpoint values of $\Theta_s$ in
Lemma~\ref{lem:quarterfamily} give the two signs.
\end{proof}

\Needspace{5\baselineskip}
\begin{lemma}\label{lem:quarterradius}
Let $e\in(0,1)\cup(2,\infty)$. If $b(e)\le\sqrt2$, then $R'(e)>0$.
\end{lemma}
\begin{proof}
Use the radius as independent variable, writing $x=g(r,e)$,
$p=g_r=1/P$, $K=1+p^2$, $Y=\arctan p$ and $B=r/2-1/r$. In this proof
primes on functions of $r$ denote $r$-derivatives. By
\eqref{eq:quartergraph} and \eqref{eq:increasingquotient},
\begin{equation}\label{eq:quartinverse}
 Y'=Bp-g/2,\qquad (gp)'=\frac{1-xP_x/P}{P^2}<0,\qquad
 gY'<-\frac{p^2}{K}.
\end{equation}
The last inequality follows from $(gp)'=p^2+gKY'$. Taking the height
variation at fixed $r$, we obtain
\[
 \eta'=K\zeta,\qquad \zeta'=BK\zeta-\eta/2,\qquad
 \eta=\partial_e g,\quad \zeta=\partial_eY.
\]
Thus $L_r\zeta=0$ for $L_r z=z''-(BKz)'+Kz/2$. To find a comparison
function, first note that $L_r p=-KgpY'$ by \eqref{eq:quartinverse}.
For a function $f$ of $g$, the product rule then gives
\[
 \frac{L_r(f(g)p)}{Kp}
 =(2f_g-gf)Y'-\tfrac12g f_g+\frac{p^2}{K}f_{gg}.
\]
Take $f(g)=1+g^2/2$ and $h=\sigma p f(g)>0$. The coefficient of
$g^2$ is chosen to cancel the quadratic term in $\zeta/h$ at the
horizontal tangent, as we verify below. With this choice the factor
$2f_g-gf=g(1-g^2/2)$ is positive on $0<g<b\le\sqrt2$. We may
therefore use \eqref{eq:quartinverse} to obtain
\[
 \frac{L_r h}{\sigma Kp}
 =(1-g^2/2)gY'-g^2/2+p^2/K
 \le-\tfrac12 g^2(1-p^2/K)<0.
\]

At the horizontal tangent $r=e$, both $\zeta$ and $h$ are singular.
We determine their ratio in the regular coordinate $x$. Differentiating
$u(g(r,e),e)=r$ gives $\eta=-\xi/P$, where $\xi=\partial_e u$ at fixed
$x$. On each arc $Y+\arctan P$ is constant. Consequently
\[
 \frac{\zeta}{h}
 =\frac{P_x\xi-P\xi_x}{\sigma(1+x^2/2)(1+P^2)}=1+O(x^4).
\]
Indeed, the numerator and denominator are even with constant term
$\sigma$. Their quadratic coefficients are $(\tau-\sigma\sigma_e)/2$
and $\sigma(1/2+\sigma^2)$, which agree by \eqref{eq:quarterexpansion}
and $\sigma_e=-1/e^2-1/2$. In fact, replacing $1+x^2/2$ by
$1+cx^2$ would give $1+(1/2-c)x^2+O(x^4)$ for the ratio.
The initial value problem is analytic at $x=0$, so for $c=1/2$
differentiation using $\partial_r=P^{-1}\partial_x$ gives
$(\zeta/h)'=O(x^2)$.

The integrating factor and its logarithmic derivative are
\[
 m_1=\frac{r\exp[-(r^2+g^2)/4]}{\sqrt K},\qquad
 \frac{m_1'}{m_1}=-BK.
\]
Since $m_1=O(x)$ and $h=O(x^{-1})$, the Wronskian
$W=m_1h^2(\zeta/h)'$ is $O(x)$ and tends to zero at $r=e$. It satisfies
\[
 W'=-m_1\zeta L_r h.
\]
Near $e$, $\zeta>0$ because $\zeta/h\to1$. While $\zeta$ is positive,
$W'>0$ in the direction of increasing $r$. On the lower arc $r>e$ and
$W>0$. On the upper arc $r<e$ and $W<0$. Thus on either arc $\zeta/h$
increases as one moves away from the horizontal tangent. This excludes a
first zero of $\zeta$ on the open arc.

At the vertical tangent $r=R$ the inverse graph extends smoothly in
$(r,e)$ because $r_s=\pm1$. There $g=b$, $p=0$ and $Y'=-b/2$.
The Wronskian has a finite, nonzero limit by regularity and its strict
monotonicity. Since $h(R)=0$, the identity
$W=m_1(h\zeta'-\zeta h')$ yields $\zeta(R)\ne0$, hence
$\zeta(R)>0$. Differentiating $Y(R(e),e)=0$ at this moving endpoint
gives $R'(e)=-\zeta(R)/Y'(R)=2\zeta(R)/b>0$.
\end{proof}

\begin{proof}[Proof of Theorem~\ref{th:main}]
For the meridian of any torus in the theorem, reflection and
Lemma~\ref{lem:chord} give $b<\sqrt2$. Lemma~\ref{lem:height} gives
$0<d<1$ and $a^2>3+\sqrt5>3+\sqrt3$. Thus the lower and upper arcs
belong to the two families of Lemma~\ref{lem:quarterfamily}.

Two meridians with the same upper intercept coincide by uniqueness
for \eqref{eq:ode}. Suppose instead that their upper intercepts satisfy
$a_1<a_2$, and denote their lower intercepts by $d_1,d_2$. For each
meridian the two arcs meet at their first vertical tangent, say
\[
 (b_i,R_i)=(b(a_i),R(a_i))=(b(d_i),R(d_i)),\qquad i=1,2.
\]
Lemma~\ref{lem:quarterwidth} gives $b_1>b_2$ on the upper family
and hence $d_1>d_2$ on the lower family. For every intermediate height
$a_1\le e\le a_2$ or $d_2\le e\le d_1$, the same monotonicity gives
$b(e)\in[b_2,b_1]\subset(0,\sqrt2)$. Lemma~\ref{lem:quarterradius}
now gives $R(a_1)<R(a_2)$ and $R(d_2)<R(d_1)$, contradicting
$R(a_i)=R(d_i)$ for $i=1,2$.

Angenent constructed a simple closed curve in $r>0$ whose arclength
parametrization and tangent angle satisfy \eqref{eq:ode}
\cite[pp.~28--29]{ang}. Its surface of revolution $\Sigma_A$ satisfies the hypotheses of the
theorem, so this curve is the unique meridian just characterized.
Aligning the rotation axes gives the asserted congruence under $O(3)$.
\end{proof}

\section{Nondegeneracy of the closed meridian}\label{sec:local}

With Theorem~\ref{th:main} proved, we turn to the linearized return
map at the closed meridian. The angle comparison of
Proposition~\ref{prop:reflect} and the endpoint comparisons of
Section~\ref{sec:orthogonal} will give two derivative signs that
exclude the eigenvalue one on a transverse section.

Let $a_*$ and $d_*$ be the upper and lower intercepts of the closed
meridian. The solution of \eqref{eq:ode} starting at $(0,a_*,0)$
traverses its right half and returns to $x=0$ with angle $-\pi$. For
initial data $(0,a,\beta)$ close to $(0,a_*,0)$, denote the radius and
lifted angle at the first return to $x=0$ by $\mathcal R(a,\beta)$ and
$-\pi+F(a,\beta)$. These are smooth functions. Indeed, $x_s$ is positive
at the initial point and negative at the return, and $x$ has a positive
minimum on the compact arc left after short pieces at both ends are
removed. Smooth dependence and transversality then preserve the first
return. For orthogonal initial data $(0,a,0)$ let $G(a)$ be the axial
coordinate at angle $-\pi$. The right half of the closed meridian has strictly negative
curvature up to and including its lower intercept, so for $a$ near $a_*$ the
angle $-\pi$ is reached at an arclength depending smoothly on $a$.

\begin{corollary}\label{cor:derivatives}
At $(a_*,0)$ one has $\mathcal R_\beta>0$ and $F_a>0$, and
$G'(a_*)<0$. The linearized return map of \eqref{eq:ode} on a section transverse
to the closed meridian has no eigenvalue equal to one.
\end{corollary}
\begin{proof}
First fix $a=a_*$ and vary $\beta$. On $d_*<r<a_*$ the right half is
a single inverse graph $x=g(r)$, smooth through the vertical tangent.
On every compact subinterval the nearby arcs also admit this
parametrization. As in Lemma~\ref{lem:quarterradius}, let $p=g_r$,
$K=1+p^2$, $Y=\arctan p$ and $B=r/2-1/r$. At fixed $r$ the variations
$\eta=\partial_\beta g$ and $\zeta=\partial_\beta Y$ satisfy
$\eta'=K\zeta$ and $\zeta'=BK\zeta-\eta/2$. Thus $L_r\zeta=0$.
Since $B'-1/2=r^{-2}$, $L_r$ is the operator in \eqref{eq:ref}
on the diagonal $y_1=y_2=Y$, where the divided difference $k$ equals
$\sec^2 Y=K$. Its value on the function $r$ satisfies
\[
 L_r(r)=-rK\big[\tfrac12+B(\log K)'\big]<0,\qquad
 B(\log K)'=2(Bp-g/4)^2-g^2/8,
\]
where we used $0<g\le b<\sqrt2$.

Near the two horizontal tangents let $\xi=\partial_\beta u$ denote
the variation of the direct graph at fixed $x$, and put $P=u_x$.
Differentiating $u(g(r,\beta),\beta)=r$ and the relation between the two
graph angles gives
\[
 \eta=-\frac{\xi}{P},\qquad
 \zeta=\frac{P_x\xi}{(1+P^2)P}-\frac{\xi_x}{1+P^2}.
\]
At the upper intercept $P=A(a_*)x+O(x^3)$ and $\xi=x+O(x^2)$, since
$u(0,\beta)=a_*$ and $u_x(0,\beta)=\tan\beta$. Hence
$\eta\to-1/A(a_*)>0$ and $\zeta\to0$ as $r\uparrow a_*$. The factor
$m_1$ of Lemma~\ref{lem:quarterradius} tends to zero there. Integrating
$(m_1\zeta)'=-m_1\eta/2$ gives
\[
 m_1(r)\zeta(r)=\tfrac12\int_r^{a_*}m_1(t)\eta(t)\,dt>0
 \qquad\text{for $r$ near $a_*$.}
\]
At a positive interior maximum of $v=\zeta/r$ we would have
$L_r\zeta=rv''+vL_r(r)<0$. Thus $v$ has no such maximum. Since $v$
is positive near $a_*$ and tends to zero there, it follows that
$\limsup_{r\downarrow d_*}\zeta(r)>0$.

At the lower intercept $P=A(d_*)x+O(x^3)$. The nearby direct graph
meets $x=0$ at height $\mathcal R(a_*,\beta)$, so
$\xi=\rho+cx+O(x^2)$ with $\rho=\mathcal R_\beta(a_*,0)$. In the
formula for $\zeta$ the constant terms $c$ and $-c$ cancel, giving
$\zeta=\rho/x+O(x)$. The positive lower-end limit superior therefore
forces $\rho>0$.

Next let $V(d,\alpha)$ be the coordinates $(b,R)$ of the first upward
vertical tangent of the arc starting at $(0,d,\alpha)$, for $(d,\alpha)$
near $(d_*,0)$. This map preserves orientation. To see this, let $f$ be
the arclength vector field in \eqref{eq:ode} and
$\omega=r\exp[-(x^2+r^2)/4]$. Since
$\operatorname{div}f=-\tfrac{d}{ds}\log\omega$, the determinant of
$f$ and the two variation vectors, multiplied by $\omega$, is constant
along the flow. Passing to the vertical tangent at its parameter-dependent
arclength adds multiples of $f$ to the variation vectors. At the
initial point the determinant is $\cos\alpha$. At the vertical tangent
the angle is fixed and $\theta_s=b/2$, so the determinant is
$(b/2)\det DV$. Thus $\det DV>0$.

Write $V_U(a)=(b(a),R(a))$ and $V_L(d)=V(d,0)$ for the two orthogonal
families. Follow a nearby orthogonal upper solution to its first return
and traverse the same segment in reverse. Reversal adds $\pi$ to the angle, so
the initial angle of this lower arc is $F(a,0)$ and its upward vertical
tangent is the downward vertical tangent of the original arc. Indeed,
the reference half has exactly one vertical tangent, where $x_s$ has a
simple zero, and $x_s$ is bounded away from zero off a neighborhood of
that point. The same holds on the nearby segments. Hence
\[
 V\big(\mathcal R(a,0),F(a,0)\big)=V_U(a).
\]
At $a=a_*$ we have $V_d=V_L'(d_*)$. Differentiating the identity and
taking the determinant with first column $V_d$ gives
\[
 F_a=\frac{b'(d_*)R'(a_*)-R'(d_*)b'(a_*)}{\det DV(d_*,0)}>0
\]
by Lemmas~\ref{lem:quarterwidth} and~\ref{lem:quarterradius}. To
compare $F$ and $G$, write $X(a,\vartheta)$
for the axial coordinate of the orthogonal upper solution at prescribed
angle $\vartheta$ near $-\pi$. Then $G(a)=X(a,-\pi)$ and
$X(a,-\pi+F(a,0))=0$. At the reference lower intercept,
$X_\vartheta=x_s/\theta_s=1/A(d_*)$. Differentiation gives
$G'(a_*)=-F_a/A(d_*)<0$.

It remains to consider a full return. In the section coordinates we
take angles modulo $2\pi$ and measure them from $0$ on the upper
section and from $-\pi$ on the lower section. The flow across the
right half of the meridian induces a local diffeomorphism
$\Psi=(\mathcal R,F)$ from the upper section to the lower one. Put
$\iota(r,t)=(r,-t)$ in either set of section coordinates. Reversing
a segment from $z$ to $\Psi(z)$ and reflecting it in $x=0$ gives a
segment in the left half-plane from $\iota\Psi(z)$ to $\iota z$.
Thus the second half-return is $\iota\Psi^{-1}\iota$ and the full
return is $\Pi=\iota\Psi^{-1}\iota\Psi$.

At $z_*=(a_*,0)$, both $z_*$ and $\Psi(z_*)=(d_*,0)$ have angle
coordinate zero. In these coordinates
\[
 D(\Psi\iota-\iota\Psi)(z_*)=
 \begin{pmatrix}0&-2\mathcal R_\beta\\ 2F_a&0\end{pmatrix},
\]
whose determinant is $4\mathcal R_\beta F_a>0$. Since
$\Psi\iota\Pi=\iota\Psi$ and $\Pi(z_*)=z_*$, differentiation gives
\[
 D(\Psi\iota)(z_*)(D\Pi(z_*)-I)=D(\iota\Psi-\Psi\iota)(z_*).
\]
Thus $D\Pi(z_*)-I$ is invertible. The section removes the tangential
variation along the flow. Changing from Euclidean arclength $s$ to
arclength for $\omega^2(\dd x^2+\dd r^2)$ multiplies $\dd s$ by
the positive factor $\omega$ and preserves the transverse return map.
Hence the meridian is a nondegenerate closed geodesic of this metric.
\end{proof}

\Needspace{12\baselineskip}\bibliographystyle{amsplain}
\bibliography{references}
\end{document}